\documentclass[11pt]{article}
\usepackage[margin=1in]{geometry}
\usepackage{amsmath,amssymb,amsthm}
\usepackage{enumitem}
\usepackage{graphicx}
\usepackage[authoryear,round]{natbib}
\usepackage[hidelinks]{hyperref}
\theoremstyle{plain}
\newtheorem{theorem}{Theorem}[section]
\newtheorem{proposition}[theorem]{Proposition}
\newtheorem{lemma}[theorem]{Lemma}
\newtheorem{corollary}[theorem]{Corollary}

\theoremstyle{definition}
\newtheorem{definition}[theorem]{Definition}

\theoremstyle{remark}
\newtheorem{remark}[theorem]{Remark}

\numberwithin{equation}{section}
\newcommand{\dd}{\,\mathrm d}
\newcommand{\Om}{\Omega}
\newcommand{\eps}{\varepsilon_1}
\newcommand{\kk}{k_1}
\newcommand{\PP}{\mathcal P}
\title{Local existence and uniqueness of weak solutions to the multidimensional Doyle--Fuller--Newman model}
\author{Shu Xu\thanks{School of Mathematical Sciences, Peking University, Beijing 100871, China (\href{mailto:mathxushu@pku.edu.cn}{\texttt{mathxushu@pku.edu.cn}}).}}
\date{}
\begin{document}
\maketitle
\begin{abstract}
Multidimensional formulations of the Doyle--Fuller--Newman model account for in-plane heterogeneities and accommodate complex electrode geometries in lithium-ion cells.
Existing well-posedness results for the coupled multiscale system, however, have largely been confined to one macroscopic dimension.
We establish local existence and uniqueness of admissible weak solutions with normalized potentials for the full isothermal model on bounded Lipschitz domains in one to three macroscopic dimensions.
The analysis allows for discontinuous electrolyte porosity and transport coefficients, as well as spatially nonuniform applied currents that are essentially bounded in time.
To preserve continuity of the normal salt flux across material interfaces, we formulate electrolyte diffusion in a porosity-weighted \(L^2\) space.
Despite the lack of macroscopic smoothing in particle diffusion, an \(L^2\) Lipschitz estimate for the reaction current enables a contraction argument for the particle surface concentration.
The analysis also yields an equivalent scale-decoupled formulation in which a memory integral replaces the microscopic diffusion equations.
\end{abstract}
\begin{quote}

\end{quote}
\section{Introduction}\label{sec:intro}

The Doyle--Fuller--Newman (DFN) model \citep{doyle_DFN_modeling_1993,fuller_simulation_1994} is the most widely used physics-based multiscale model for lithium-ion cells.
Its classical pseudo-two-dimensional (P2D) formulation couples macroscopic transport through the cell thickness with microscopic radial diffusion in active material particles.
This formulation assumes uniformity along the electrode layers and therefore cannot resolve in-plane heterogeneities, which can significantly affect the performance of large-format cells \citep{zhang_current_2013,timms_pouch_2021,drummond_graded_2025}.
It also restricts the range of admissible electrode geometries \citep{cross_viability_2025}.

Extending macroscopic transport to two or three spatial dimensions while retaining radial particle diffusion gives rise to the pseudo-three-dimensional (P3D) and pseudo-four-dimensional (P4D) models, respectively.
These models have been used for electrode shape optimization \citep{joly_geometric_2025} and simulations of complex electrode geometries \citep{roy_scalable_2026}.
Finite element error estimates for both models require sufficiently regular solutions \citep{xu2024DFNsemiFEM,xu_twice_2026}.
A fundamental question is whether the full multidimensional DFN system admits a unique weak solution, at least locally in time.


Early mathematical analyses focused on a reduced macroscopic model without particle diffusion.
\citet{wu_well-posedness_2006} proved local existence in one to three spatial dimensions using Schauder's fixed-point theorem and established uniqueness of the normalized potentials for a prescribed concentration.
More recently, \citet{xu_life_2023} derived a lower bound on the lifespan of weak solutions in dimensions $d\geq 2$.
Neither work, however, established uniqueness for the reduced macroscopic system.

In one macroscopic dimension, \citet{kroener_mathematical_2016} extended the local existence theory to include particle diffusion under the assumption of constant electrolyte diffusivity and porosity.
Uniqueness was established under additional regularity assumptions across material interfaces that are not guaranteed by the existence theorem.
Allowing for discontinuous electrolyte diffusivity, \citet{diaz_well-posedness_2019} subsequently proved local existence and uniqueness of piecewise weak--mild solutions for a nonisothermal DFN model.
Their analysis retained the assumption of constant electrolyte porosity and required a piecewise continuous applied current.

We establish local existence and uniqueness of admissible weak solutions with normalized potentials for the full isothermal DFN system on bounded Lipschitz domains in one to three macroscopic dimensions. Uniqueness requires no additional regularity beyond that of the weak solution class.
Electrolyte porosity and transport coefficients may jump across material interfaces, and the applied current may vary in space and be essentially bounded in time.
We also derive an equivalent scale-decoupled formulation in which a memory integral replaces the microscopic diffusion equations.

For prescribed concentrations, the potentials satisfy a nonlinear elliptic system. The reaction current may grow arbitrarily fast with the magnitude of the overpotential, which energy estimates alone cannot control pointwise in two or three dimensions. We extend the monotonicity argument of \citet{diaz_well-posedness_2019} by applying the Browder--Minty theorem to a truncated system. A simultaneous Stampacchia iteration for both potentials yields uniform \(L^\infty\) bounds and allows us to remove the truncation.

In the electrolyte mass balance, the porosity multiplies the time derivative and may jump across electrode--separator interfaces. Absorbing it into the diffusivity would generally alter the continuity condition for the normal salt flux. We therefore construct the Neumann semigroup in a porosity-weighted \(L^2\) space to retain the divergence structure of the diffusion term. For prescribed particle surface concentrations, the \(L^2\)-to-\(L^\infty\) smoothing property of this semigroup and an \(L^2\) Lipschitz estimate for the reaction current yield a contraction in the electrolyte concentration.

In contrast to electrolyte diffusion, particle diffusion provides no smoothing in the macroscopic variable. Since the embedding \(H^1\hookrightarrow L^\infty\) used by \citet{diaz_well-posedness_2019} fails in higher dimensions, we instead exploit the \(L^2\) Lipschitz estimate for the reaction current. Lifting the radial diffusion problem to a three-dimensional ball yields an \(O(t^{-1/2})\) bound for the kernel governing the surface response to the reaction current. Its integrability near \(t=0\) enables a second contraction argument for the particle surface concentration and closes the multiscale coupling.

\section{The DFN model and main result}
\label{sec:dim-model}

We consider a multidimensional extension of the isothermal dual-insertion model of \citet{fuller_simulation_1994} with a binary monovalent electrolyte.
We assume a constant cation transference number and concentration-independent electrolyte and solid diffusivities.

\subsection{Geometry and governing equations}
\begin{figure}[htbp]
  \centering
  \includegraphics{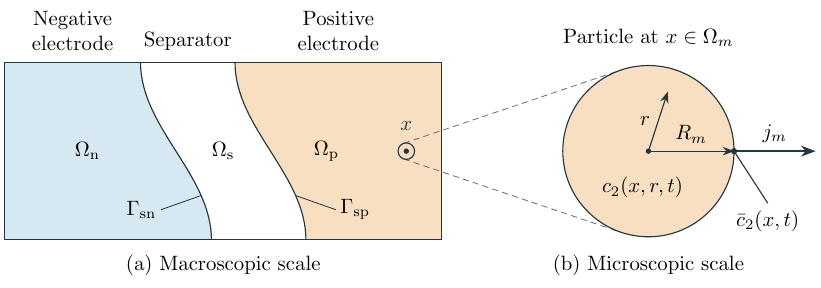}
  \caption{(a) A cell with curved electrode--separator interfaces.
  (b) A representative particle at $x\in\Omega_m$.
  The surface concentration $\bar c_2(x,t)=c_2(x,R_m,t)$ enters the reaction law for $J$, which in turn determines the outward molar flux $j_m=J/(a_mF)$.}
  \label{fig:dim-cell}
\end{figure}

Let $\Omega\subset\mathbb R^d$ denote the cell domain, with $d\in\{1,2,3\}$.
The negative electrode $\Omega_{\rm n}$, separator $\Omega_{\rm s}$ and positive electrode $\Omega_{\rm p}$ are open subregions of $\Omega$.
Excluding the internal interfaces, we denote the electrolyte and solid regions by
\[
 \Omega_1=\Omega_{\rm n}\cup\Omega_{\rm s}\cup\Omega_{\rm p},
 \qquad \Omega_2=\Omega_{\rm n}\cup\Omega_{\rm p},
\]
respectively.
Throughout, $m\in\{\mathrm n,\mathrm p\}$ indexes the electrodes.
We denote the internal electrode--separator interface by $\Gamma_{\mathrm{s}m}=\Omega\cap\partial\Omega_{\rm s}\cap\partial\Omega_m$.
At each $x\in\Omega_m$, the particle radius is $R_m$.
The particle domain is $\Omega_{2r}=\bigcup_m\Omega_m\times(0,R_m)$.
Figure~\ref{fig:dim-cell} illustrates the two scales for a layered cell.

The macroscopic unknowns are the electrolyte salt concentration $c_1(x,t)$ and the electrolyte and solid potentials $\phi_1(x,t)$ and $\phi_2(x,t)$, respectively.
The microscopic unknown is the lithium concentration $c_2(x,r,t)$ in the particle at $x$, where $r$ denotes the radial coordinate.

Conservation of mass and charge at the macroscopic scale gives
\begin{subequations}\label{dim:balances}
\begin{align}
 \partial_t(\varepsilon_1 c_1)+\nabla\!\cdot N_1
   &= (1-t_+^0)J/F &&\text{in }\Omega_1,\label{dim:salt}\\
 \nabla\!\cdot i_1 &= J &&\text{in }\Omega_1,\label{dim:charge-e}\\
 \nabla\!\cdot i_2 &= -J &&\text{in }\Omega_2.\label{dim:charge-s}
\end{align}
At the particle scale, conservation of lithium gives
\begin{equation}
 \partial_t c_2+\frac{1}{r^2}\partial_r(r^2 N_2)=0
 \qquad\text{in }\Omega_{2r}.\label{dim:solid}
\end{equation}
\end{subequations}
Here $\varepsilon_1$ is the electrolyte volume fraction, $t_+^0$ the cation transference number, and $F$ the Faraday constant.
The volumetric reaction current $J$ vanishes in the separator.

The diffusive salt flux $N_1$, the radial lithium flux $N_2$, and the electrolyte and solid current densities $i_1,i_2$ satisfy the constitutive relations
\begin{subequations}\label{dim:constitutive}
\begin{align}
 N_1&=-k_1\nabla c_1,\qquad N_2=-k_{2m}\partial_r c_2,\label{dim:fluxes}\\
 i_1&=-\kappa_1(x,c_1)\left[
 \nabla\phi_1-\frac{2R_{\rm g}T_*}{F}(1-t_+^0)
 \left(1+\frac{\partial\ln f_\pm}{\partial\ln c_1}\right)\nabla\ln c_1
 \right],\qquad i_2=-\sigma\nabla\phi_2.\label{dim:currents}
\end{align}
\end{subequations}
Here $k_1$ is the effective salt diffusivity and $k_{2m}$ the solid-state lithium diffusivity in electrode $m$.
The effective electrolyte and solid-phase conductivities are $\kappa_1$ and $\sigma$, respectively.
The electrolyte current follows concentrated solution theory \citep{doyle_DFN_modeling_1993,doyle_erratum_2018}, with $\phi_1$ measured against a lithium reference electrode at the local electrolyte concentration.
The quantities $f_\pm$, $R_{\rm g}$ and $T_*$ denote the mean ionic activity coefficient, the gas constant and the absolute temperature, respectively.

On each electrode $\Omega_m$, Faraday's law relates the volumetric reaction current $J$ to the outward molar flux $j_m$ of lithium at the particle surface,
\begin{equation}
 J=a_m F j_m,\label{dim:particle-bc}
\end{equation}
where $a_m$ is the active surface area per unit electrode volume.
With $\bar c_2(x,t)=c_2(x,R_m,t)$, the overpotential is given by
\begin{equation}
 \eta=\phi_2-\phi_1-U_m(x,\bar c_2),\label{dim:eta}
\end{equation}
and $J$ obeys the Butler--Volmer law
\begin{equation}
 J=a_m i_{0,m}(x,c_1,\bar c_2)
 \left[\exp\!\left(\frac{\alpha_{a,m}F\eta}{R_{\rm g}T_*}\right)
       -\exp\!\left(-\frac{\alpha_{c,m}F\eta}{R_{\rm g}T_*}\right)\right].
 \label{dim:bv}
\end{equation}
Here $U_m$ is the equilibrium potential, $i_{0,m}$ the exchange current per unit active surface area, and $\alpha_{a,m},\alpha_{c,m}$ the anodic and cathodic transfer coefficients, respectively.

Let $\mathbf n$ denote the outward unit normal of the phase under consideration.
The applied current density $I$ is positive outwards and is extended by zero from the collectors $\Gamma\subset\partial\Omega_2$ to the remaining electrode boundaries.
The external current and salt-flux conditions are
\begin{equation}
 N_1\cdot\mathbf n=i_1\cdot\mathbf n=0 \quad\text{on }\partial\Omega,
 \qquad i_2\cdot\mathbf n=I \quad\text{on }\partial\Omega_2.\label{dim:bc}
\end{equation}
On $\Gamma_{\mathrm{s}m}$ the transmission conditions are
\[
 [c_1]=[\phi_1]=0,\qquad
 [N_1\cdot\mathbf n]=[i_1\cdot\mathbf n]=0,\qquad
 i_2\cdot\mathbf n=0,
\]
where $[\,\cdot\,]$ denotes the jump across the interface and $\mathbf n$ points from the electrode into the separator on both sides.

Radial symmetry and the interfacial reaction impose the particle boundary conditions
\[
 N_2(x,0,t)=0,\qquad
 N_2(x,R_m,t)=j_m(x,t)=\frac{J(x,t)}{a_m F},
 \qquad x\in\Omega_m.
\]
We prescribe $c_1(0)=c_{10}$ and $c_2(0)=c_{20}$ and write $\bar c_{20}(x)=c_{20}(x,R_m)$ for the initial particle surface concentration on $\Omega_m$.

\subsection{Reformulation and assumptions}
To rewrite the electrolyte current in terms of a modified potential, fix a reference concentration $c_{\rm ref}>0$ and set
\[
 \Psi(c)=\frac{2R_{\rm g}T_*}{F}(1-t_+^0)
 \ln\frac{c f_\pm(c)}{c_{\rm ref}f_\pm(c_{\rm ref})}.
\]
Then \eqref{dim:currents} gives
\[
 i_1=-\kappa_1(x,c_1)\nabla\bigl(\phi_1-\Psi(c_1)\bigr).
\]
The potentials are determined up to a common additive constant at each time, which we fix by imposing
\begin{equation}
 \int_\Omega \bigl(\phi_1-\Psi(c_1)\bigr)\dd x=0 .
 \label{dim:gauge}
\end{equation}

We retain the overpotential \eqref{dim:eta} and allow the Butler--Volmer law \eqref{dim:bv} to be replaced by
\begin{equation}\label{dim:reaction}
 J=\mathcal J_m(x,c_1,\bar c_2,\eta)\qquad\text{in }\Omega_m.
\end{equation}
We make the following assumptions on a prescribed interval $[0,T]$.
\begin{enumerate}[label=(A\arabic*),font=\bfseries,leftmargin=*]
\item\label{ass:geometry} \textit{Geometry and material parameters.}
The cell $\Omega$ is a bounded, connected Lipschitz domain.
The electrodes are disjoint, connected Lipschitz subdomains of positive measure separated by $\Omega_{\rm s}$.
The three regions partition $\Omega$ up to null sets.
The time-independent coefficients $\varepsilon_1,k_1$ on $\Omega$ and $\sigma$ on $\Omega_2$ are measurable and satisfy
\[
 0<\varepsilon_*\le\varepsilon_1\le\varepsilon^*,\qquad
 0<k_*\le k_1\le k^*,\qquad
 0<\sigma_*\le\sigma\le\sigma^*
 \quad\text{a.e.}
\]
The parameters $R_m,k_{2m},a_m$, the maximum solid concentration $c_{2,\max,m}$ and the temperature $T_*$ are positive constants, and $t_+^0$ is constant.
\item\label{ass:initial} \textit{Initial concentrations.}
Let
\[
 K_e=[c_e^-,c_e^+]\subset(0,\infty),\qquad
 K_m=[c_m^-,c_m^+]\subset(0,c_{2,\max,m}).
\]
The initial data $c_{10}\in C(\overline\Omega)$ and $c_{20}\in L^\infty(\Omega_m;C([0,R_m]))$ satisfy, for some $\delta>0$,
\[
\begin{aligned}
 c_e^-+\delta&\le c_{10}(x)\le c_e^+-\delta
 &&\text{for all }x\in\overline\Omega,\\
 c_m^-+\delta&\le c_{20}(x,r)\le c_m^+-\delta
 &&\text{for a.e. }x\in\Omega_m,\ \text{all }r\in[0,R_m].
\end{aligned}
\]
\item\label{ass:constitutive} \textit{Constitutive functions.}
The functions $\kappa_1(x,c)$ and $U_m(x,s)$ are measurable in $x$, uniformly bounded and uniformly Lipschitz in $c\in K_e$ and $s\in K_m$, respectively.
Moreover, $\kappa_1(x,c)\ge\kappa_*>0$ and $f_\pm\in C^1((0,\infty))$ is positive.
\item\label{ass:current} \textit{Applied current.}
For some $2<q<\infty$,
\[
 I\in L^\infty(0,T;L^q(\partial\Omega_2)),\qquad
 \int_{\partial\Omega_2}I(t)\dd S=0
 \quad\text{for a.e. }t\in(0,T).
\]
\item\label{ass:kinetics} \textit{Reaction kinetics.}
The reaction law $\mathcal J_m(x,c,s,\eta)$ is measurable in $x$ and vanishes at $\eta=0$.
For a.e. $x\in\Omega_m$, all $(c,s)\in K_e\times K_m$ and all $\eta,\eta'\in\mathbb R$,
\[
 \bigl(\mathcal J_m(x,c,s,\eta)-\mathcal J_m(x,c,s,\eta')\bigr)
 (\eta-\eta')\ge b_*|\eta-\eta'|^2
\]
with a uniform constant $b_*>0$.
On $K_e\times K_m\times[-M,M]$ the law is Lipschitz in $(c,s,\eta)$ for each $M>0$, with a constant $L_M$ independent of $x$ and $m$.
\end{enumerate}

\begin{remark}[Butler--Volmer kinetics]\label{dim:kinetics}
The classical Butler--Volmer law \eqref{dim:bv} satisfies \ref{ass:kinetics} provided that $\alpha_{a,m},\alpha_{c,m}>0$ are constants and $i_{0,m}(x,c,s)$ is measurable in $x$, uniformly bounded and uniformly Lipschitz in $(c,s)\in K_e\times K_m$, with $i_{0,m}\ge i_*>0$ there.
Set $\beta_{j,m}=\alpha_{j,m}F/(R_{\rm g}T_*)$ for $j\in\{a,c\}$.
For \eqref{dim:bv},
\[
 \partial_\eta\mathcal J_m
 =a_m i_{0,m}(x,c,s)
 \bigl(\beta_{a,m}e^{\beta_{a,m}\eta}+
       \beta_{c,m}e^{-\beta_{c,m}\eta}\bigr)
 \ge i_*\min_{m,j}a_m\beta_{j,m}>0,
\]
since one of the two exponentials is always $\ge 1$.
The mean value theorem gives strong monotonicity.
Both exponentials and their derivatives are bounded on $[-M,M]$, giving the required Lipschitz bound.
\end{remark}

\subsection{Weak formulation and main result}
Spaces and boundary integrals on $\Omega_2$ are understood electrodewise.
In one dimension we use counting measure on the boundary.
We abbreviate $L^p$ norms by $\|\cdot\|_p$ when the domain is clear.
Set $V=H^1(\Omega)$ and $V_s=H^1(\Omega_{\rm n})\oplus H^1(\Omega_{\rm p})$.
For the scalar radius $r\in(0,R_m)$ we use the weighted spaces
\[
 H_m=L^2((0,R_m),r^2\dd r),\qquad
 V_m=H_r^1(0,R_m)=\{v\in H_m:v'\in H_m\},
\]
where $v'$ is the distributional derivative on $(0,R_m)$ and $\|v\|_{V_m}^2=\|v\|_{H_m}^2+\|v'\|_{H_m}^2$.
Put $\mathcal H_m=L^2(\Omega_m;H_m)$ and $\mathcal V_m=L^2(\Omega_m;V_m)$.
Applying \citet[Lemma~3]{bermejo_numerical_2021} on $[R_m/2,R_m]$ gives
\begin{equation}\label{dim:trace}
 \|\gamma_m u\|_{L^2(\Omega_m)}\le C_m\|u\|_{\mathcal V_m},
 \qquad (\gamma_m u)(x)=u(x,R_m).
\end{equation}
Since every $v\in V_m$ has a continuous representative on $[R_m/2,R_m]$, the trace $\gamma_m$ preserves the bounds $c_m^-\le u\le c_m^+$.

\begin{definition}[Weak solution]\label{dim:def}
A quadruple $(\phi_1,\phi_2,c_1,c_2)$ is an admissible normalized weak solution on $[0,\tau]$ if the following conditions hold, with all conditions involving $m$ imposed on each electrode.
\begin{enumerate}[label=\textup{(\roman*)},leftmargin=*,itemsep=2pt]
\item \textit{Regularity.}
\[
\begin{aligned}
 c_1&\in C([0,\tau];L^2(\Omega))\cap L^2(0,\tau;V),
 &\partial_t(\varepsilon_1 c_1)&\in L^2(0,\tau;V^*),\\
 c_2&\in C([0,\tau];\mathcal H_m)\cap L^2(0,\tau;\mathcal V_m),
 &\partial_t c_2&\in L^2(0,\tau;\mathcal V_m^*).
\end{aligned}
\]
The potentials satisfy $(\phi_1,\phi_2)\in L^2(0,\tau;V\times V_s)$.
\item \textit{Admissibility and normalization.}
The concentrations satisfy $c_1(x,t)\in K_e$ and $c_2(x,r,t)\in K_m$ almost everywhere, and the potentials satisfy \eqref{dim:gauge} for almost every $t$.
With $\bar c_2=\gamma_m c_2$ on $\Omega_m$, the reaction current $J$ defined by \eqref{dim:eta} and \eqref{dim:reaction} belongs to $L^2(0,\tau;L^2(\Omega_2))$.
\item \textit{Initial conditions.}
\[
 c_1(0)=c_{10}\quad\text{in }L^2(\Omega),\qquad
 c_2(0)=c_{20}\quad\text{in }\mathcal H_m.
\]
\item \textit{Variational identities.}
For almost every $t\in(0,\tau)$ and all $(w,z,v,h)\in V\times V_s\times V\times\mathcal V_m$, we have
\begin{align}
 \int_\Omega \kappa_1(x,c_1)\nabla(\phi_1-\Psi(c_1))\cdot\nabla w\dd x
 &=\int_{\Omega_2} Jw\dd x,\label{dim:weak-e}\\
 \int_{\Omega_2}\sigma\nabla\phi_2\cdot\nabla z\dd x
 &=-\int_{\Omega_2} Jz\dd x-\int_{\partial\Omega_2}Iz\dd S,\label{dim:weak-s}\\
 \langle\partial_t(\varepsilon_1 c_1),v\rangle
  +\int_\Omega k_1\nabla c_1\cdot\nabla v\dd x
 &=\frac{1-t_+^0}{F}\int_{\Omega_2} Jv\dd x,\label{dim:weak-c}\\
 \langle\partial_t c_2,h\rangle
 +\int_{\Omega_m}\!\int_0^{R_m}
       k_{2m}\partial_r c_2\,\partial_r h\,r^2\dd r\dd x
 &=-\frac{R_m^2}{a_mF}\int_{\Omega_m}J\gamma_m h\dd x.
 \label{dim:weak-p}
\end{align}
\end{enumerate}
\end{definition}

\begin{theorem}[Local existence and uniqueness]\label{dim:main}
\emergencystretch=1.5em
\setlength{\jot}{2pt}
Under assumptions \textup{\ref{ass:geometry}--\ref{ass:kinetics}}, there exists \mbox{$\tau\in(0,T]$} such that the DFN system with reaction law \eqref{dim:reaction} admits a unique admissible normalized weak solution in the sense of Definition~\ref{dim:def}.
Moreover,
\[
\begin{aligned}
 c_1&\in C([0,\tau];C(\overline\Omega)),
 & c_2&\in C([0,\tau];L^2(\Omega_m;C([0,R_m]))),\\
 \phi_1&\in L^\infty((0,\tau)\times\Omega),
 & \phi_2,J&\in L^\infty((0,\tau)\times\Omega_2).
\end{aligned}
\]
\end{theorem}

\section{The normalized potential problem}
We first study the elliptic subsystem \eqref{dim:weak-e}--\eqref{dim:weak-s} for prescribed electrolyte concentration $c$, particle surface concentration $s$ and applied current density $\iota$ at a fixed time.
The main difficulty is that \ref{ass:kinetics} imposes no upper growth restriction on the reaction law.
We address this difficulty by a monotone truncation and derive uniform bounds on the potentials and the reaction current.
We further establish an $L^2(\Omega_2)$ Lipschitz estimate for the reaction current, which underpins the contraction arguments in Sections~4 and~5.

\subsection{The truncated potential problem}\label{sec:pot-data}
Throughout this section, $c$ and $s$ are measurable functions with $c(x)\in K_e$ a.e. in $\Omega$ and $s(x)\in K_m$ a.e. in $\Omega_m$.
Let $\iota\in L^q(\partial\Omega_2)$ satisfy
\[
 \int_{\partial\Omega_2}\iota\dd S=0,\qquad
 \|\iota\|_{L^q(\partial\Omega_2)}\le M_I,
\]
where $M_I=\|I\|_{L^\infty(0,T;L^q(\partial\Omega_2))}$.

In view of \eqref{dim:gauge}, we introduce the transformed potentials $u=\phi_1-\Psi(c)$, $v=\phi_2$ and the normalized space
\[
 Y=\left\{(u,v)\in V\times V_s:\int_\Omega u\dd x=0\right\}
\]
with the product norm.
Define the bounded linear operator $D:V\times V_s\to L^2(\Omega_2)$ by
\[
 DU=v-u|_{\Omega_2},\qquad U=(u,v).
\]
By \eqref{dim:eta} and \eqref{dim:reaction}, $J=B_{c,s}(x,DU)$, where
\[
 B_{c,s}(x,\xi)=\mathcal J_m\bigl(x,c(x),s(x),\xi-\Psi(c(x))-U_m(x,s(x))\bigr),
 \qquad x\in\Omega_m .
\]
We suppress $x$ and write $B=B_{c,s}$ for fixed concentrations.
By \ref{ass:constitutive} and \ref{ass:kinetics}, $B$ is strongly monotone with constant $b_*$, uniformly Lipschitz on bounded intervals and satisfies $|B(0)|\le C$, where $C$ is independent of $c$ and $s$.

For $U=(u,v)$ and $W=(w,z)$ in $V\times V_s$, set
\[
\begin{aligned}
 a_c(U,W)&=\int_\Omega\kappa_1(x,c)\nabla u\cdot\nabla w\dd x
 +\int_{\Omega_2}\sigma\nabla v\cdot\nabla z\dd x,\\
 \langle\mathfrak l_\iota,W\rangle&=-\int_{\partial\Omega_2}\iota z\dd S .
\end{aligned}
\]
The transformed problem is to find $U\in Y$ with $J=B_{c,s}(DU)\in L^2(\Omega_2)$ such that
\begin{equation}\label{testpot}
 a_c(U,W)+\int_{\Omega_2}J\,DW\dd x=\langle\mathfrak l_\iota,W\rangle,\qquad W\in Y .
\end{equation}
Since $\iota$ has zero integral, subtracting the mean of $w$ from both components extends the identity to all $W\in V\times V_s$.
The same argument applies to the truncated problem below.

Under \ref{ass:kinetics}, $B(DU)$ need not belong to $L^2(\Omega_2)$ for every $U\in Y$.
To obtain a well-defined operator from $Y$ into $Y^*$ while preserving strong monotonicity, we extend $B$ affinely outside $[-N,N]$.
For $N\ge1$, set
\[
 T_N(\xi)=\max\{-N,\min\{\xi,N\}\},\qquad
 B_N(\xi)=B(T_N(\xi))+b_*(\xi-T_N(\xi)).
\]
Define $\mathcal A_N:Y\to Y^*$ by
\[
 \langle\mathcal A_N U,W\rangle=a_c(U,W)+\int_{\Omega_2}B_N(DU)\,DW\dd x .
\]

\begin{lemma}\label{pot:truncated}
For every $N\ge1$ there is a unique $U_N=(u_N,v_N)\in Y$ satisfying $\mathcal A_N U_N=\mathfrak l_\iota$.
Moreover, $\|U_N\|_Y\le C$ independently of $N$.
\end{lemma}
\begin{proof}
Since $B(\xi)-b_*\xi$ is nondecreasing, so is $B_N(\xi)-b_*\xi$.
Thus for all $\xi,\zeta\in\mathbb R$,
\[
 (B_N(\xi)-B_N(\zeta))(\xi-\zeta)\ge b_*|\xi-\zeta|^2 .
\]
The local Lipschitz estimate for $B$ and the affine extension give $|B_N(\xi)-B_N(\zeta)|\le C_N|\xi-\zeta|$.
Hence $\mathcal A_N$ is Lipschitz continuous and therefore hemicontinuous.
Moreover, $B_N(0)=B(0)$ and the trace inequality give $\|\mathcal A_N 0\|_{Y^*}+\|\mathfrak l_\iota\|_{Y^*}\le C$ independently of $N$.

By Poincar\'e's inequality on $\Omega$ and the identity $v=DU+u|_{\Omega_2}$,
\begin{equation}\label{pot:poincare}
 \|U\|_Y^2\le C\bigl(\|\nabla u\|_2^2+\|\nabla v\|_2^2+\|DU\|_2^2\bigr),\qquad U\in Y .
\end{equation}
For $U,U'\in Y$, set $\delta U=U-U'=(\delta u,\delta v)$.
Uniform ellipticity, strong monotonicity of $B_N$ and \eqref{pot:poincare} yield
\begin{align*}
 \langle\mathcal A_N U-\mathcal A_N U',\delta U\rangle
 &\ge \kappa_*\|\nabla\delta u\|_2^2+\sigma_*\|\nabla\delta v\|_2^2
       +b_*\|D(\delta U)\|_2^2\\
 &\ge \alpha\|\delta U\|_Y^2 ,
\end{align*}
where $\alpha>0$ is independent of $N$.
Taking $U'=0$ gives $\langle\mathcal A_N U,U\rangle\ge\alpha\|U\|_Y^2-C\|U\|_Y$.
The Browder--Minty theorem \citep{minty1963monotonicity,browder1965nonlinear} therefore gives a solution $U_N$ of $\mathcal A_N U_N=\mathfrak l_\iota$.
Strong monotonicity gives uniqueness and the uniform estimate
\[
 \alpha\|U_N\|_Y^2
 \le\langle\mathfrak l_\iota-\mathcal A_N 0,U_N\rangle\le C\|U_N\|_Y .\qedhere
\]
\end{proof}

\subsection{Uniform bounds for the potentials}
In dimensions two and three, the energy estimate of Lemma~\ref{pot:truncated} does not provide the pointwise control needed to remove the truncation.
We obtain such control by a simultaneous Stampacchia iteration for both potentials.

\begin{lemma}\label{pot:bounded}
The solutions of Lemma~\ref{pot:truncated} satisfy
\[
 \max\{\|u_N\|_\infty,\|v_N\|_\infty\}\le K
\]
with $K$ independent of $N$.
\end{lemma}
\begin{proof}
We truncate both potentials at the same level to exploit the monotonicity of the reaction term.
Write $(u,v)=U_N$ and $a_+=\max\{a,0\}$.
For $\ell>0$ set
\[
 w=(u-\ell)_+,\qquad z=(v-\ell)_+,\qquad
 G_\ell=\|\nabla w\|_2+\|\nabla z\|_2 ,
\]
\[
 \Phi(\ell)=|\{u>\ell\}|+|\{v>\ell\}|+
       |\{\operatorname{Tr}v>\ell\}|_{\partial\Omega_2},
\]
where $\operatorname{Tr}$ denotes the boundary trace on $\partial\Omega_2$ and the last term denotes surface measure.
Chebyshev's inequality and the uniform bound in Lemma~\ref{pot:truncated} give
\[
 \ell^2 \Phi(\ell)\le \|u\|_2^2+\|v\|_2^2+
 \|\operatorname{Tr}v\|_{L^2(\partial\Omega_2)}^2
 \le C\|U_N\|_Y^2\le C .
\]
By the Sobolev and trace embeddings for $d\le3$,
\begin{align*}
 S_\ell&:=\|w\|_4+\|z\|_4+\|\operatorname{Tr}z\|_{L^4(\partial\Omega_2)}\\
 &\le C(G_\ell+\|w\|_2+\|z\|_2)
 \le C G_\ell+C \Phi(\ell)^{1/4}S_\ell .
\end{align*}
Choose $\ell_0$ independently of $N$ so that $\Phi(\ell_0)\le1$ and $C \Phi(\ell_0)^{1/4}\le1/2$.
Then $S_\ell\le 2C G_\ell$ for $\ell\ge \ell_0$.

Since $r\mapsto(r-\ell)_+$ and $B_N$ are nondecreasing,
\[
 [B_N(v-u)-B_N(0)](z-w)\ge0\quad\text{a.e. in }\Omega_2 .
\]
Testing the truncated equation with $(w,z)$ and using H\"older's inequality and $\operatorname{Tr}z=(\operatorname{Tr}v-\ell)_+$, we obtain
\begin{align*}
 G_\ell^2
 &\le C\left(\int_{\Omega_2}|B_N(0)|(w+z)\dd x
       +\int_{\partial\Omega_2}|\iota|\operatorname{Tr}z\dd S\right)\\
 &\le C\left[\Phi(\ell)^{3/4}(\|w\|_4+\|z\|_4)
 + \Phi(\ell)^{3/4-1/q}\|\iota\|_{L^q(\partial\Omega_2)}
                 \|\operatorname{Tr}z\|_{L^4(\partial\Omega_2)}\right]\\
 &\le C \Phi(\ell)^{3/4-1/q}G_\ell .
\end{align*}
For $h>\ell\ge \ell_0$,
\[
 (h-\ell)\Phi(h)^{1/4}\le S_\ell\le C G_\ell\le C \Phi(\ell)^{3/4-1/q},
\]
and hence, since $q>2$ by \ref{ass:current},
\begin{equation}\label{pot:levels}
 \Phi(h)\le C(h-\ell)^{-4}\Phi(\ell)^\beta,\qquad \beta=3-4/q>1 .
\end{equation}
For $\rho>0$ and $j\ge0$, set
\[
 \ell_j=\ell_0+\rho(1-2^{-j}),\qquad
 \lambda=\frac{4}{\beta-1},\qquad
 a_j=2^{\lambda j}\Phi(\ell_j).
\]
Since $\ell_{j+1}-\ell_j=\rho 2^{-j-1}$, \eqref{pot:levels} yields
\[
 a_{j+1}\le C \rho^{-4}2^{4+\lambda}
 2^{[4-\lambda(\beta-1)]j}a_j^\beta
 =C \rho^{-4}2^{4+\lambda}a_j^\beta .
\]
Choose $\rho$ so that $C \rho^{-4}2^{4+\lambda}\le1$.
Then $a_0\le1$ implies $a_j\le1$ for all $j$, whence
\[
 0\le \Phi(\ell_0+\rho)\le \Phi(\ell_j)\le2^{-\lambda j}\longrightarrow0 .
\]
Thus $u,v\le K:=\ell_0+\rho$ almost everywhere.
Applying the same argument to $(-u,-v)$ with reaction law $-B_N(-\xi)$ and current $-\iota$ yields $u,v\ge-K$ almost everywhere.
\end{proof}

\subsection{Solvability and Lipschitz stability}
The uniform bounds allow us to remove the truncation and apply the local Lipschitz estimates for the reaction law on a fixed bounded interval of overpotentials.

\begin{proposition}[The normalized potential problem]\label{pot}
Problem \eqref{testpot} has a unique solution $U=(u,v)\in Y$ with $J=B_{c,s}(DU)\in L^2(\Omega_2)$.
Moreover,
\[
 \|U\|_Y+\|u\|_\infty+\|v\|_\infty+\|J\|_\infty\le C .
\]
For two sets of data $(c,s,\iota)$ and $(c',s',\iota')$ with corresponding solutions $(U,J)$ and $(U',J')$, write $\delta c=c-c'$ and similarly for the other quantities.
Then
\begin{equation}\label{potlip}
 \|\delta U\|_Y+\|\delta J\|_2
 \le C\bigl(\|\delta c\|_\infty+\|\delta s\|_2
                    +\|\delta\iota\|_{L^q(\partial\Omega_2)}\bigr).
\end{equation}
The constant $C$ is independent of both sets of data.
\end{proposition}
\begin{proof}
Choose $N>2K$ with $K$ as in Lemma~\ref{pot:bounded}.
The solution $U_N$ of Lemma~\ref{pot:truncated} satisfies
\[
 |DU_N|\le 2K<N,\qquad B_N(DU_N)=B(DU_N)
 \quad\text{a.e. in }\Omega_2 .
\]
Thus $U_N$ solves \eqref{testpot}, and the local Lipschitz bound for $B$ gives $\|J\|_\infty\le C$.

For two solutions in $Y$ with the same data, $\delta J,D(\delta U)\in L^2(\Omega_2)$.
Testing the difference with $\delta U$ and using strong monotonicity and \eqref{pot:poincare} gives
\[
 0\ge \kappa_*\|\nabla\delta u\|_2^2+\sigma_*\|\nabla\delta v\|_2^2
      +b_*\|D(\delta U)\|_2^2
 \ge \alpha\|\delta U\|_Y^2 .
\]
Thus every solution in this class coincides with the bounded solution constructed above.

For different data, set $\kappa=\kappa_1(x,c)$ and $\delta\kappa=\kappa_1(x,c)-\kappa_1(x,c')$.
We decompose
\[
 \delta J=B_{c,s}(DU)-B_{c,s}(DU')+R,\qquad
 R=B_{c,s}(DU')-B_{c',s'}(DU').
\]
Subtracting \eqref{testpot} for the two sets of data and testing with $\delta U$ gives
\begin{align*}
 &\int_\Omega\kappa|\nabla\delta u|^2\dd x
 +\int_{\Omega_2}\sigma|\nabla\delta v|^2\dd x
 +\int_{\Omega_2}[B_{c,s}(DU)-B_{c,s}(DU')]\,D(\delta U)\dd x\\
 &\qquad=-\int_\Omega\delta\kappa\nabla u'\cdot\nabla\delta u\dd x
 -\int_{\Omega_2}R\,D(\delta U)\dd x
 -\int_{\partial\Omega_2}\delta\iota\,\operatorname{Tr}\delta v\dd S .
\end{align*}
Since $|DU'|\le 2K$, assumptions \ref{ass:constitutive} and \ref{ass:kinetics} yield
\[
\begin{aligned}
 |R|&\le C\bigl(|\delta c|+|\delta s|+|\Psi(c)-\Psi(c')|+|U_m(x,s)-U_m(x,s')|\bigr)\\
 &\le C(|\delta c|+|\delta s|).
\end{aligned}
\]
Moreover, $\|\delta\kappa\|_\infty\le C\|\delta c\|_\infty$.
Using strong monotonicity, \eqref{pot:poincare} and the trace inequality, we obtain
\begin{align*}
 \alpha\|\delta U\|_Y^2
 &\le \|\delta\kappa\|_\infty\|\nabla u'\|_2\|\nabla\delta u\|_2
 +\|R\|_2\|D(\delta U)\|_2
 +C\|\delta\iota\|_{L^q(\partial\Omega_2)}\|\delta v\|_{V_s}\\
 &\le C\bigl(\|\delta c\|_\infty+\|\delta s\|_2
       +\|\delta\iota\|_{L^q(\partial\Omega_2)}\bigr)\|\delta U\|_Y .
\end{align*}
Finally, $\|\delta J\|_2\le C\|D(\delta U)\|_2+\|R\|_2$ gives \eqref{potlip}.
\end{proof}

\begin{corollary}[Boundedness of the potentials and reaction current]\label{pot:weak-bounds}
Every admissible normalized weak solution in the sense of Definition~\ref{dim:def} satisfies
\[
 \phi_1\in L^\infty((0,\tau)\times\Om),\qquad
 \phi_2,J\in L^\infty((0,\tau)\times\Omega_2).
\]
\end{corollary}
\begin{proof}
For almost every $t$, the Sobolev chain rule and \eqref{dim:gauge} give $(\phi_1(t)-\Psi(c_1(t)),\phi_2(t))\in Y$.
Since \eqref{dim:weak-e}--\eqref{dim:weak-s} yield \eqref{testpot} with $J(t)\in L^2(\Omega_2)$, the conclusion follows from uniqueness and the uniform bounds in Proposition~\ref{pot}.
\end{proof}

\section{The macroscopic problem with prescribed surface concentration}
We now study the macroscopic system \eqref{dim:weak-e}--\eqref{dim:weak-c} for a prescribed particle surface concentration $s$.
A macroscopic weak solution satisfies the conditions of Definition~\ref{dim:def} with $\bar c_2=s$, omitting those on the particle concentration $c_2$.
Combining the stability estimate \eqref{potlip} with the $L^2$-to-$L^\infty$ smoothing property of the diffusion semigroup, we establish local existence and uniqueness and the Lipschitz dependence of the reaction current on $s$.

\subsection{The weighted Neumann semigroup}
Since the porosity $\eps$ in \eqref{dim:weak-c} may jump across material interfaces, we incorporate it into the measure to preserve the divergence structure of the diffusion term and the continuity of the normal salt flux.
Set
\[
 \dd\mu=\eps\dd x,\qquad H=L^2(\Om,\mu),\qquad X=C(\overline\Om).
\]
Then $\langle\partial_t(\eps c_1),v\rangle=\frac{\mathrm d}{\mathrm dt}(c_1,v)_H$ for $v\in V$, in the sense of distributions in time.

On $H$, consider the symmetric form
\[
 \mathfrak a(u,v)=\int_\Om\kk\nabla u\cdot\nabla v\dd x,
 \qquad D(\mathfrak a)=V.
\]
By \ref{ass:geometry}, the norms of $H$ and $L^2(\Om)$ are equivalent, and $\mathfrak a$ is densely defined, nonnegative and closed, with form norm equivalent to the $H^1$ norm.
Let $A$ be the associated nonnegative self-adjoint operator in $H$.
Then $u\in D(A)$ and $Au=h$ if and only if $u\in V$, $h\in H$ and
\[
 \mathfrak a(u,v)=(h,v)_H\qquad\text{for all }v\in V.
\]
The compact embedding $V\hookrightarrow H$ implies that $A$ has compact resolvent.
Let $(e_j)_{j\ge1}$ be an orthonormal eigenbasis of $H$, with $Ae_j=\lambda_j e_j$ and $\lambda_j\ge0$.
By the spectral theorem \citep[see][Thms.~6.11 and~7.7]{brezis_functional_2011}, $-A$ generates a strongly continuous contraction semigroup $(\PP(t))_{t\ge0}$ on $H$.
\begin{equation}\label{eq:semigroup}
 \PP(t)h=e^{-tA}h
   =\sum_{j=1}^\infty e^{-t\lambda_j}(h,e_j)_H e_j,
 \qquad h\in H,\quad t\ge0 .
\end{equation}
Since $\sup_{\lambda\ge0}\lambda e^{-t\lambda}=(et)^{-1}$, $u(t)=\PP(t)h$ belongs to $D(A)$ and satisfies $u'(t)+Au(t)=0$ in $H$ for $t>0$.

\begin{lemma}\label{lem:semigroup}
Suppose that \ref{ass:geometry} holds.
\begin{enumerate}[label=\textup{(\roman*)},leftmargin=*,itemsep=2pt]
\item For $t\ge0$, $\PP(t)$ preserves positivity and constants and is contractive on $L^\infty(\Om)$.
\item For every $t>0$, $\PP(t)H\subset X$.
Moreover,
\begin{equation}\label{eq:l2-to-c}
 \|\PP(t)h\|_X\le Ct^{-d/4}\|h\|_H,
 \qquad h\in H,\quad 0<t\le1,
\end{equation}
where $C$ depends only on $\Om$ and the bounds on $\eps$ and $\kk$ in \ref{ass:geometry}.
\item The restriction of $\PP$ to $X$ is a strongly continuous contraction semigroup.
\end{enumerate}
\end{lemma}

\begin{proof}
\textup{(i)} For $\nu>0$ and $h\in H$ with $h\ge0$, let $u=R_\nu h=(\mathrm{Id}+\nu A)^{-1}h$.
Testing the resolvent equation with $u^-=\max\{-u,0\}$ gives
\[
 \|u^-\|_H^2+\nu\mathfrak a(u^-,u^-)=-(h,u^-)_H\le0.
\]
Hence $R_\nu$ is positive.
By \eqref{eq:semigroup} and dominated convergence,
\[
 R_{t/n}^nh\longrightarrow\PP(t)h
 \quad\text{in }H\qquad(h\in H,\ t>0),
\]
so $\PP(t)$ is positive.
Since $A1=0$, we have $\PP(t)1=1$.
Positivity and self-adjointness then give
\begin{align*}
 |\PP(t)h|&\le\PP(t)|h|\le\|h\|_\infty,
 &&h\in L^\infty(\Om),\\
 \|\PP(t)h\|_{L^1(\mu)}&\le (|h|,\PP(t)1)_H=\|h\|_{L^1(\mu)},
 &&h\in H.
\end{align*}

\smallskip
\noindent\textup{(ii)} Since $\PP(t)H\subset D(A)$ for $t>0$, we first show that $D(A)\subset X$.
For $d=1$, this follows from the Sobolev embedding $V\hookrightarrow X$.
For $d=2,3$, each $v\in D(A)$ is a weak solution of the homogeneous Neumann problem with right-hand side $\eps Av\in L^2(\Om)$.
Since $4>d$, \citet[Prop.~3.6]{nittka_regularity_2011} with $p=4$ yields $v\in X$.

To prove \eqref{eq:l2-to-c}, let $\mathcal E$ be the extension operator of \citet[Chap.~VI, Thm.~5]{stein_singular_1970}, which is bounded simultaneously on $L^1$ and $H^1$.
For $v\in V$ and $\rho>0$, Plancherel's theorem and \ref{ass:geometry} give
\begin{align*}
 \|v\|_H^2
 &\le C\left(\int_{|\xi|\le\rho}|\widehat{\mathcal E v}|^2\dd\xi
       +\int_{|\xi|>\rho}|\widehat{\mathcal E v}|^2\dd\xi\right)\\
 &\le C\left(\rho^d\|\mathcal E v\|_{L^1(\mathbb R^d)}^2
       +\rho^{-2}\|\nabla \mathcal E v\|_{L^2(\mathbb R^d)}^2\right)\\
 &\le C\left(\rho^d\|v\|_{L^1(\mu)}^2
       +\rho^{-2}(\mathfrak a(v,v)+\|v\|_H^2)\right).
\end{align*}
For $v\ne0$, choosing
\[
 \rho^{d+2}=
 \frac{\mathfrak a(v,v)+\|v\|_H^2}{\|v\|_{L^1(\mu)}^2}
\]
yields the weighted Nash inequality
\begin{equation}\label{eq:nash}
 \|v\|_H^{2+4/d}\le C(\mathfrak a(v,v)+\|v\|_H^2)\|v\|_{L^1(\mu)}^{4/d}.
\end{equation}

To account for the lower-order term in \eqref{eq:nash}, set $u(t)=e^{-t}\PP(t)h$ and $E(t)=\|u(t)\|_H^2$ for $0\ne h\in H$.
Since $u'=-(A+\mathrm{Id})u$, \eqref{eq:nash} and $L^1(\mu)$ contractivity yield
\[
 -E'(t)=2\bigl(\mathfrak a(u,u)+E(t)\bigr)
 \ge c\,E(t)^{1+2/d}\|h\|_{L^1(\mu)}^{-4/d}.
\]
Integrating the differential inequality for $E^{-2/d}$ yields
\[
 E(t)^{-2/d}\ge E(0)^{-2/d}+ct\|h\|_{L^1(\mu)}^{-4/d},
 \qquad
 \|\PP(t)h\|_H\le C e^t t^{-d/4}\|h\|_{L^1(\mu)} .
\]
For $v\in H$ and $0<t\le1$, self-adjointness and duality give
\[
 \|\PP(t)v\|_X
 =\sup_{\substack{h\in H\\ \|h\|_{L^1(\mu)}\le1}}
 |(v,\PP(t)h)_H|\le Ct^{-d/4}\|v\|_H .
\]

\smallskip
\noindent\textup{(iii)} By \textup{(i)} and \textup{(ii)}, it suffices to prove strong continuity at zero in $X$.
For $d=1$, $V$ is dense in $X$, and spectral calculus and dominated convergence give $\PP(t)v\to v$ in the form norm as $t\downarrow0$ for every $v\in V$, hence also in $X$.

For $d=2,3$, the form $\mathfrak a(\cdot,\cdot)+(\cdot,\cdot)_H$ is coercive by \ref{ass:geometry}.
By \citet[Lemma~4.2]{nittka_regularity_2011} and the density of $C^\infty(\overline\Om)$ in $X$, the solutions $v\in V$ of
\[
 \mathfrak a(v,w)+(v,w)_H=\int_\Om\psi w\dd x\qquad(w\in V),
 \qquad \psi\in C^\infty(\overline\Om),
\]
are dense in $X$.
Each such $v$ belongs to $D(A)$ and satisfies $Av=\eps^{-1}\psi-v\in L^\infty(\Om)$.
For $h\in H$, self-adjointness and $L^1(\mu)$ contractivity give
\begin{align*}
 |(\PP(t)v-v,h)_H|
 &=\left|\int_0^t(Av,\PP(s)h)_H\dd s\right|\\
 &\le t\|Av\|_\infty\|h\|_{L^1(\mu)}.
\end{align*}
Hence $\|\PP(t)v-v\|_X\le t\|Av\|_\infty$.

In either case, density and contractivity give strong continuity at zero, and the semigroup property completes the proof.
\end{proof}

\begin{lemma}\label{lem:duhamel}
Let $0<\tau\le1$, $f_0\in X$ and $g\in L^\infty(0,\tau;H)$.
Set
\[
 W(t)=\int_0^t\PP(t-s)g(s)\dd s.
\]
Then $w(t)=\PP(t)f_0+W(t)$ is the unique weak solution of
\[
 \frac{\mathrm d}{\mathrm dt}(w,v)_H+\mathfrak a(w,v)=(g,v)_H
 \quad(v\in V),\qquad w(0)=f_0,
\]
in the class
\[
 w\in C([0,\tau];H)\cap L^2(0,\tau;V),\qquad
 \partial_t(\eps w)\in L^2(0,\tau;V^*).
\]
Moreover, $w\in C([0,\tau];X)$ and
\begin{equation}\label{eq:duhamel-bound}
 \|W(t)\|_X\le \frac{C}{1-d/4}\,t^{1-d/4}\|g\|_{L^\infty(0,\tau;H)}
 \qquad(0\le t\le\tau).
\end{equation}
If $g\in L^\infty((0,\tau)\times\Om)$, then
\[
 \|W(t)\|_X\le t\|g\|_{L^\infty((0,\tau)\times\Om)}.
\]
\end{lemma}

\begin{proof}
Strong continuity on $H$ and dominated convergence give $w\in C([0,\tau];H)$ with $w(0)=f_0$.
By \eqref{eq:semigroup}, the coefficients $y_j(t)=(w(t),e_j)_H$ belong to $W^{1,\infty}(0,\tau)$ and satisfy
\[
 y_j'+\lambda_jy_j=(g,e_j)_H,\qquad y_j(0)=(f_0,e_j)_H.
\]
Multiplying by $y_j$, integrating and summing over $j$, we obtain by Parseval's identity and monotone convergence
\[
 \tfrac12\|w(t)\|_H^2+
 \sum_{j=1}^\infty\lambda_j\int_0^t|y_j(s)|^2\dd s
 =\tfrac12\|f_0\|_H^2+\int_0^t(g(s),w(s))_H\dd s.
\]
Since $V=D(A^{1/2})$ \citep[Thm.~10.7 and Eq.~(10.7)]{schmudgen_unbounded_2012}, it follows that $w\in L^2(0,\tau;V)$.
Density of the span of the $e_j$ in $V$ gives the variational identity in distributions and hence $\partial_t(\eps w)\in L^2(0,\tau;V^*)$.
Conversely, every weak solution satisfies the same scalar initial value problems, which proves uniqueness.

Since $\PP(\cdot)h\in C((0,\infty);X)$ for $h\in H$ by Lemma~\ref{lem:semigroup}(ii)--(iii), simple-function approximation of $g$ gives strong measurability of the integrand in $X$.
By \eqref{eq:l2-to-c},
\begin{align*}
 \|W(t)\|_X
 &\le C\int_0^t(t-s)^{-d/4}\|g(s)\|_H\dd s\\
 &\le \frac{C}{1-d/4}\,t^{1-d/4}\|g\|_{L^\infty(0,\tau;H)}.
\end{align*}
The second estimate follows from Lemma~\ref{lem:semigroup}(i).

For $0<\delta<\tau$, set
\[
 W_\delta(t)=\PP(\delta)W((t-\delta)^+).
\]
Since $W\in C([0,\tau];H)$, Lemma~\ref{lem:semigroup}(ii) gives $W_\delta\in C([0,\tau];X)$.
By the semigroup property and \eqref{eq:l2-to-c},
\begin{align*}
 \|W(t)-W_\delta(t)\|_X
 &=\left\|\int_{(t-\delta)^+}^t\PP(t-s)g(s)\dd s\right\|_X\\
 &\le \frac{C}{1-d/4}\,\delta^{1-d/4}\|g\|_{L^\infty(0,\tau;H)}.
\end{align*}
Thus $W_\delta\to W$ uniformly in $X$, and Lemma~\ref{lem:semigroup}(iii) yields $w\in C([0,\tau];X)$.
\end{proof}

\subsection{Local solvability and Lipschitz stability}
Combining Proposition~\ref{pot} with the Duhamel representation in Lemma~\ref{lem:duhamel}, we derive a fixed-point formulation of the macroscopic system in terms of the electrolyte concentration.
In view of \eqref{potlip}, we work in the spaces
\[
 \mathcal C_\tau=C([0,\tau];X),\qquad
 \mathcal S_\tau=C([0,\tau];L^2(\Omega_2)),
\]
where $0<\tau\le\min\{1,T\}$.
Consider the nonempty closed subsets
\[
\begin{aligned}
 D_\tau&=\{c\in\mathcal C_\tau:c(0)=c_{10},\ c_e^-\le c(t)\le c_e^+
                \text{ on }\overline\Om\},\\
 E_\tau&=\{s\in\mathcal S_\tau:s(0)=\bar c_{20},\ c_m^-\le s(t)\le c_m^+
                \text{ a.e. in }\Omega_m\},
\end{aligned}
\]
with the inequalities imposed for every $t\in[0,\tau]$ and, in the second line, on each electrode.

Fix $s\in E_\tau$.
For $c\in D_\tau$, let $U[c,s](t)$ and $J[c,s](t)$ be the transformed potentials and reaction current corresponding to $(c(t),s(t),I(t))$ for a.e. $t$.
By \ref{ass:current} and Proposition~\ref{pot}, the pair $(U[c,s],J[c,s])$ is strongly measurable in $Y\times L^2(\Omega_2)$ and satisfies
\[
 U[c,s]\in L^\infty(0,\tau;Y),\qquad
 \|J[c,s]\|_{L^\infty((0,\tau)\times\Omega_2)}\le M,
\]
with $M$ independent of $c,s,\tau$.
Extending $J[c,s]$ by zero to $\Om$, set
\[
 g[c,s]=\frac{1-t_+^0}{F\eps}J[c,s]\in L^\infty(0,\tau;H).
\]
By Lemma~\ref{lem:duhamel}, the solution of the electrolyte mass balance \eqref{dim:weak-c} with this reaction current defines a map $\mathcal F_s:D_\tau\to\mathcal C_\tau$ via
\[
 (\mathcal F_s c)(t)=\PP(t)c_{10}+\int_0^t\PP(t-h)g[c,s](h)\dd h.
\]

\begin{proposition}[The macroscopic problem]\label{macro}
There exists $\tau_0\in(0,\min\{1,T\}]$ such that, for every $0<\tau\le\tau_0$, each $s\in E_\tau$ determines a unique macroscopic weak solution $(\phi_1,\phi_2,c_s)$.
Moreover, $c_s\in D_\tau$, and the corresponding reaction currents $J_s=J[c_s,s]$ satisfy
\begin{equation}\label{macroest}
 \|J_s\|_{L^\infty((0,\tau)\times\Omega_2)}\le M,\qquad
 \|J_s-J_{s'}\|_{L^\infty(0,\tau;L^2(\Omega_2))}\le L\|s-s'\|_{\mathcal S_\tau},
\end{equation}
for all $s,s'\in E_\tau$, with $M,L$ independent of $\tau,s,s'$.
\end{proposition}
\begin{proof}
We first apply Banach's fixed-point theorem to $\mathcal F_s$ on $D_\tau$.
For $c\in D_\tau$, \ref{ass:initial}, Lemma~\ref{lem:semigroup}(i) and Lemma~\ref{lem:duhamel} give
\begin{align*}
 c_e^-+\delta&\le\PP(t)c_{10}\le c_e^+-\delta,\\
 \|(\mathcal F_s c)(t)-\PP(t)c_{10}\|_X
 &\le t\|g[c,s]\|_{L^\infty((0,\tau)\times\Om)}
 \le t\,\frac{|1-t_+^0|M}{F\varepsilon_*}.
\end{align*}
Hence $\mathcal F_s(D_\tau)\subset D_\tau$ whenever
\begin{equation}\label{eq:macro-selfmap}
 \tau\frac{|1-t_+^0|M}{F\varepsilon_*}\le\delta.
\end{equation}
For two pairs $(c,s),(c',s')\in D_\tau\times E_\tau$, write $\delta J=J[c,s]-J[c',s']$ and similarly for $\delta g$.
For almost every $t$,
\[
 \|\delta g(t)\|_H^2=\frac{(1-t_+^0)^2}{F^2}
 \int_{\Omega_2}\frac{|\delta J(t)|^2}{\eps}\dd x
 \le C\|\delta J(t)\|_2^2 .
\]
By \eqref{eq:duhamel-bound} and \eqref{potlip}, with $\theta=1-d/4>0$,
\begin{equation}\label{eq:macro-joint}
\begin{aligned}
 \|\mathcal F_s c-\mathcal F_{s'}c'\|_{\mathcal C_\tau}
 &\le C\tau^\theta\|\delta g\|_{L^\infty(0,\tau;H)}\\
 &\le C\tau^\theta\|\delta J\|_{L^\infty(0,\tau;L^2(\Omega_2))}\\
 &\le C_0\tau^\theta
 \bigl(\|c-c'\|_{\mathcal C_\tau}+\|s-s'\|_{\mathcal S_\tau}\bigr).
\end{aligned}
\end{equation}
Here $C_0$ is independent of $\tau$ and both pairs of concentrations.
Choose $\tau_0\in(0,\min\{1,T\}]$ sufficiently small that the self-mapping condition \eqref{eq:macro-selfmap} holds for $\tau=\tau_0$ and $C_0\tau_0^\theta\le\tfrac12$.
Taking $s'=s$ in \eqref{eq:macro-joint} shows that $\mathcal F_s$ is a contraction on $D_\tau$ for every $0<\tau\le\tau_0$.
Hence $\mathcal F_s$ has a unique fixed point $c_s\in D_\tau$.

We next show that the fixed-point problem is equivalent to the macroscopic weak formulation.
By Lemma~\ref{lem:duhamel}, $c_s$ satisfies \eqref{dim:weak-c} with $J_s=J[c_s,s]$.
Write $(u,v)=U[c_s,s]$.
Proposition~\ref{pot} and the Sobolev chain rule show that $(u+\Psi(c_s),v,c_s)$ is a macroscopic weak solution.
Conversely, let $(\phi_1,\phi_2,c)$ be any macroscopic weak solution.
As in the proof of Corollary~\ref{pot:weak-bounds}, $J\in L^\infty((0,\tau)\times\Omega_2)$.
Lemma~\ref{lem:duhamel} yields $c\in\mathcal C_\tau$, which together with Definition~\ref{dim:def}(ii)--(iii) gives $c\in D_\tau$.
By Proposition~\ref{pot} and uniqueness in Lemma~\ref{lem:duhamel},
\[
 J=J[c,s],\qquad c=\mathcal F_s c.
\]
Hence $c=c_s$ by uniqueness of the fixed point, and Proposition~\ref{pot} determines the potentials uniquely.

Finally, to prove the Lipschitz estimate in \eqref{macroest}, we use \eqref{eq:macro-joint} to obtain
\begin{align*}
 \|c_s-c_{s'}\|_{\mathcal C_\tau}
 &=\|\mathcal F_s c_s-\mathcal F_{s'}c_{s'}\|_{\mathcal C_\tau}\\
 &\le\tfrac12\bigl(\|c_s-c_{s'}\|_{\mathcal C_\tau}+\|s-s'\|_{\mathcal S_\tau}\bigr),
\end{align*}
whence $\|c_s-c_{s'}\|_{\mathcal C_\tau}\le\|s-s'\|_{\mathcal S_\tau}$.
Since the applied current is the same, \eqref{potlip} yields
\begin{align*}
 \|J_s-J_{s'}\|_{L^\infty(0,\tau;L^2(\Omega_2))}
 &\le C\bigl(\|c_s-c_{s'}\|_{\mathcal C_\tau}+\|s-s'\|_{\mathcal S_\tau}\bigr)\\
 &\le 2C\|s-s'\|_{\mathcal S_\tau}.
\end{align*}
This proves \eqref{macroest} with $L=2C$.
\end{proof}

\section{Microscale diffusion and the full DFN system}
The reaction current $J_s$ obtained in Proposition~\ref{macro} determines the boundary flux for particle diffusion.
To close the multiscale coupling, we seek a unique $s$ that coincides with the resulting particle surface concentration.

\subsection{Radial lifting and the boundary response kernel}
Lifting \eqref{dim:weak-p} to a three-dimensional ball replaces the singular radial operator by the Laplacian.
This allows us to construct the boundary response kernel using the Neumann heat semigroup.

Fix an electrode $\Omega_m$ and write $R=R_m$, $k=k_{2m}$ and $\ell_m=1/(a_mF)$.
At each macroscopic point $x\in\Omega_m$, let $y\in B_R\subset\mathbb R^3$ denote the microscopic position relative to the particle center, so that $r=|y|$.
By \citet[Theorem~2.3(2)]{guedes_de_figueiredo_sobolev_2011}, after rescaling the unit ball, the lift $(\mathcal L v)(y)=v(|y|)$ maps $V_m$ onto
\[
 H^1_{\rm rad}(B_R)=
 \{U\in H^1(B_R):U\circ Q=U\ \text{a.e. for every }Q\in SO(3)\}.
\]
Polar integration and the trace on the outer annulus give
\[
 \|\mathcal L v\|_{H^1(B_R)}^2=4\pi\|v\|_{V_m}^2,\qquad
 \operatorname{Tr}_{\partial B_R}\mathcal L v=v(R)
 \quad\text{a.e. on }\partial B_R .
\]

Set
\[
 \mathcal H=L^2(\Omega_m\times B_R),\qquad
 \mathcal V=L^2(\Omega_m;H^1(B_R)),\qquad U_0=\mathcal L c_{20}.
\]
Since the flux is uniform on each particle surface, it acts through the boundary functional
\[
 \Lambda\varphi=\int_{\partial B_R}\operatorname{Tr}\varphi\dd S,
 \qquad \varphi\in H^1(B_R).
\]
Both $\mathcal L$ and $\Lambda$ act pointwise in $x$.

For a prescribed reaction current $J$, the Neumann problem on the ball is to find
\[
 U\in C([0,\tau];\mathcal H)\cap L^2(0,\tau;\mathcal V),\qquad
 \partial_t U\in L^2(0,\tau;\mathcal V^*)
\]
with $U(0)=U_0$ satisfying, for a.e. $t$ and all $\varphi\in\mathcal V$,
\begin{equation}\label{eq:ball-weak}
 \langle\partial_t U,\varphi\rangle
 +k(\nabla_y U,\nabla_y\varphi)_{\mathcal H}
 =-\ell_m\int_{\Omega_m}J\Lambda\varphi\dd x.
\end{equation}

\begin{lemma}\label{lem:radial}
Let $J\in L^2(0,\tau;L^2(\Omega_m))$.
The radial problem \eqref{dim:weak-p} with $c_2(0)=c_{20}$ and the Neumann problem \eqref{eq:ball-weak} with $U(0)=U_0$ admit unique weak solutions $c_2$ and $U$, respectively, related by $U=\mathcal L c_2$.
Here $c_2$ has the regularity specified in Definition~\ref{dim:def}(i).
\end{lemma}
\begin{proof}
The separable Hilbert space $\mathcal V$ embeds continuously and densely into $\mathcal H$.
The form $a(U,\varphi)=k(\nabla_y U,\nabla_y\varphi)_{\mathcal H}$ is bounded on $\mathcal V$ and satisfies
\[
 a(U,U)+k\|U\|_{\mathcal H}^2=k\|U\|_{\mathcal V}^2.
\]
By the trace theorem,
\[
 \left|\ell_m\int_{\Omega_m}J(t)\Lambda\varphi\dd x\right|
 \le C\|J(t)\|_{L^2(\Omega_m)}\|\varphi\|_{\mathcal V}.
\]
Thus the right-hand side of \eqref{eq:ball-weak} belongs to $L^2(0,\tau;\mathcal V^*)$.
As $U_0\in\mathcal H$, existence and uniqueness follow from \citet[Ch.~3, Theorem~4.1 and Remark~4.3]{lions_magenes_nonhomogeneous_1972}.

Since rotations in $y$ preserve the equation and the data, uniqueness implies that $U$ is radial.
Write $U=\mathcal L c_2$.
For $h\in\mathcal V_m$, polar integration gives
\[
 (U,\mathcal L h)_{\mathcal H}=4\pi(c_2,h)_{\mathcal H_m},\quad
 (\nabla_y U,\nabla_y\mathcal L h)_{\mathcal H}
 =4\pi(\partial_r c_2,\partial_r h)_{\mathcal H_m},\quad
 \Lambda(\mathcal L h)=4\pi R^2\gamma_m h.
\]
Differentiating the first identity in the sense of distributions gives $\langle\partial_t c_2,h\rangle=(4\pi)^{-1}\langle\partial_t U,\mathcal L h\rangle$, so $\partial_t c_2\in L^2(0,\tau;\mathcal V_m^*)$.
Testing \eqref{eq:ball-weak} with $\mathcal L h$ and dividing by $4\pi$ yields \eqref{dim:weak-p}, with $c_2(0)=c_{20}$ since $U(0)=U_0$.

Conversely, let $c_2$ solve \eqref{dim:weak-p} with $c_2(0)=c_{20}$.
For $U=\mathcal L c_2$, the same identities yield \eqref{eq:ball-weak} in the sense of distributions in time for radial tests.
For $\varphi\in\mathcal V$, its rotational average
\[
 (\mathcal A\varphi)(x,y)=\int_{SO(3)}\varphi(x,Qy)\dd Q
\]
belongs to $\mathcal L(\mathcal V_m)$ since rotations act isometrically on $\mathcal V$ and the average is radial.
Here $\dd Q$ is normalized Haar measure.
Rotations preserve the Dirichlet form and fix $U$, so averaging gives
\[
 (\nabla_y U,\nabla_y\mathcal A\varphi)_{\mathcal H}
 =(\nabla_y U,\nabla_y\varphi)_{\mathcal H}.
\]
Likewise, $(U,\mathcal A\varphi)_{\mathcal H}=(U,\varphi)_{\mathcal H}$ and $\Lambda\mathcal A\varphi=\Lambda\varphi$.
Thus $U$ satisfies \eqref{eq:ball-weak} for all $\varphi\in\mathcal V$, and the bounds above give $\partial_t U\in L^2(0,\tau;\mathcal V^*)$.
Uniqueness for \eqref{eq:ball-weak} and injectivity of $\mathcal L$ imply uniqueness for \eqref{dim:weak-p}.
\end{proof}

To represent the boundary forcing in \eqref{eq:ball-weak}, let $P(t)$ be the Neumann heat semigroup on $B_R$ generated by $k\Delta_y$.
Denote the $L^2(B_R)$ inner product by $(\cdot,\cdot)_B$.
For $t>0$ and $h\in L^2(B_R)$, the spectral theorem gives
\[
 k\|\nabla_y P(t)h\|_2^2
 \le\sup_{\lambda\ge0}(\lambda e^{-2t\lambda})\|h\|_2^2
 =(2et)^{-1}\|h\|_2^2 .
\]
Thus $\Lambda P(t)$ is bounded on $L^2(B_R)$ by the trace theorem.
Define $b(t)\in L^2(B_R)$ by
\begin{equation}\label{surfacefunctional}
 (b(t),h)_B=\Lambda P(t)h,\qquad h\in L^2(B_R).
\end{equation}

\begin{lemma}\label{lem:ball-bound}
The response kernel $b$ defined by \eqref{surfacefunctional} is radial and belongs to $C((0,\infty);C(\overline B_R))$.
Writing $b_\partial(t)$ for its boundary value, we have
\begin{equation}\label{b-bound}
 0\le b(y,t)\le b_\partial(t)\le C_{R,k} t^{-1/2}
 \qquad (0<t\le1,\ y\in\overline B_R).
\end{equation}
\end{lemma}
\begin{proof}
For $0<s<t$ and $h\in L^2(B_R)$, \eqref{surfacefunctional} and self-adjointness give
\[
 (b(t),h)_B=\Lambda P(s)P(t-s)h
 =(b(s),P(t-s)h)_B=(P(t-s)b(s),h)_B.
\]
Hence $b(t)=P(t-s)b(s)$, and Lemma~\ref{lem:semigroup}(ii)--(iii) with unit weight gives the asserted continuity.
By \eqref{surfacefunctional}, $b(t)$ is nonnegative and radial since $P(t)$ preserves positivity and commutes with rotations, while $\Lambda$ is positive and rotation invariant.

To estimate $b_\partial(t)$, apply the divergence theorem to $y|\varphi|^2$ and use density to obtain, for $\varphi\in H^1(B_R)$,
\[
 R\|\operatorname{Tr}\varphi\|_{L^2(\partial B_R)}^2
 =3\|\varphi\|_2^2+2\int_{B_R}\varphi\,y\cdot\nabla_y\varphi\dd y
 \le C\|\varphi\|_2\|\varphi\|_{H^1(B_R)}.
\]
For $0<t\le1$, contractivity and the spectral estimate preceding \eqref{surfacefunctional} give
\[
 \|\operatorname{Tr}P(t)h\|_{L^2(\partial B_R)}^2
 \le C\|P(t)h\|_2\|P(t)h\|_{H^1(B_R)}
 \le Ct^{-1/2}\|h\|_2^2.
\]
Thus $\|b(t)\|_2=\sup_{\|h\|_2=1}|\Lambda P(t)h|\le Ct^{-1/4}$.
Using radial symmetry, $b(t)=P(t/2)b(t/2)$ and \eqref{surfacefunctional}, we obtain
\begin{equation}\label{eq:sphere-square}
 |\partial B_R|\,b_\partial(t)
 =\Lambda P(t/2)b(t/2)=\|b(t/2)\|_2^2\le Ct^{-1/2}.
\end{equation}

To prove radial monotonicity, we approximate surface measure by smooth nonnegative radial densities $f_n$ of mass $|\partial B_R|$.
Choose $f_n$ nondecreasing in radius, supported in $R-1/n<|y|\le R$ and constant near the sphere.
The smooth, compatible data give a classical radial solution $w=P(t)f_n$ whose radial derivative $z=\partial_r w$ satisfies
\[
 z_t=k(z_{rr}+2z_r/r-2z/r^2),\qquad z(0,t)=z(R,t)=0,\qquad z(r,0)=f_n'(r)\ge0.
\]
Fix $T_1>0$.
At a negative minimum on $[0,R]\times[0,T_1]$ we would have $0<r<R$, $t>0$, $z_r=0$ and $z_{rr}\ge0$, whence
\[
 0\ge z_t\ge-2kz/r^2>0.
\]
Thus $P(t)f_n$ is nondecreasing in radius.

For fixed $t>0$, polar integration gives $f_n\dd y\rightharpoonup\dd S|_{\partial B_R}$ as measures on $\overline B_R$.
Since $P(t/2)h$ is continuous for $h\in L^2(B_R)$,
\[
 (P(t/2)f_n,h)_B=(f_n,P(t/2)h)_B
 \longrightarrow\Lambda P(t/2)h=(b(t/2),h)_B.
\]
For each $y\in\overline B_R$, the functional $h\mapsto(P(t/2)h)(y)$ is bounded on $L^2(B_R)$ by Lemma~\ref{lem:semigroup}(ii) and the semigroup property.
Applying it to the weakly convergent sequence gives $(P(t)f_n)(y)\to b(y,t)$.
Thus $b(t)$ is nondecreasing in radius, and \eqref{eq:sphere-square} yields \eqref{b-bound}.
\end{proof}

\subsection{Representation and stability of the particle concentration}
We now derive a Duhamel representation for the weak solution of \eqref{dim:weak-p} obtained in Lemma~\ref{lem:radial}.
The integrable singularity in the boundary response estimate \eqref{b-bound} yields a factor of order $\sqrt{\tau}$ in the concentration estimates.

Since $P(t)$ preserves radial symmetry, we define on each electrode
\[
 \PP_m(t)=\mathcal L^{-1}P(t)\mathcal L,\qquad
 b_m(r,t)=b(y,t)\quad (|y|=r,\ t>0).
\]
The lift is an isometry in the supremum norm, so $\PP_m(t)$ is a strongly continuous contraction semigroup on $C([0,R_m])$ that preserves order and constants.

\begin{proposition}[The particle diffusion problem]\label{response}
Let $0<\tau\le1$ and $J\in L^\infty((0,\tau)\times\Omega_2)$.
On each electrode $\Omega_m$, the weak solution $c_{2,J}$ of \eqref{dim:weak-p} with $c_{2,J}(0)=c_{20}$ is given by
\begin{equation}\label{particleformula}
 c_{2,J}(x,r,t)=(\PP_m(t)c_{20}(x,\cdot))(r)
       -\ell_m\int_0^t b_m(r,t-s)J(x,s)\dd s .
\end{equation}
Moreover,
\[
 c_{2,J}\in C([0,\tau];L^2(\Omega_m;C([0,R_m]))).
\]
The surface trace $\bar c_{2,J}=\gamma_m c_{2,J}$ on each $\Omega_m$ belongs to $\mathcal S_\tau$ and satisfies $\bar c_{2,J}(0)=\bar c_{20}$.

For $0\le t\le\tau$,
\begin{equation}\label{particle:range}
 \|c_{2,J}(t)-\PP_m(t)c_{20}\|_{L^\infty(\Omega_m;C([0,R_m]))}
 \le 2C_b\sqrt t\,\|J\|_{L^\infty((0,\tau)\times\Omega_m)} .
\end{equation}
For two currents $J,J'$ and the same initial data,
\begin{equation}\label{particle:stability}
 \|\bar c_{2,J}-\bar c_{2,J'}\|_{\mathcal S_\tau}
 \le 2C_b\sqrt\tau\,\|J-J'\|_{L^\infty(0,\tau;L^2(\Omega_2))}.
\end{equation}
The constant $C_b$ is independent of $\tau,J,J'$ and the electrode.
\end{proposition}
\begin{proof}
Let $U_J=\mathcal L c_{2,J}$ be the solution of \eqref{eq:ball-weak} given by Lemma~\ref{lem:radial}.
Choose an orthonormal Neumann eigenbasis $(\psi_j)$ of $-k\Delta_y$ in $L^2(B_R)$ with eigenvalues $\mu_j$.
Testing \eqref{eq:ball-weak} with $\chi(x)\psi_j(y)$ for arbitrary $\chi\in L^2(\Omega_m)$ gives, in $L^2(\Omega_m)$,
\[
 U_j'+\mu_j U_j=-\ell_m J\Lambda\psi_j,\qquad
 U_j(t)=(U_J(t),\psi_j)_B.
\]
Hence
\[
 U_j(t)=e^{-\mu_jt}(U_0,\psi_j)_B
 -\ell_m\Lambda\psi_j\int_0^t e^{-\mu_j(t-s)}J(s)\dd s.
\]
By \eqref{surfacefunctional}, $(b(t),\psi_j)_B=e^{-\mu_jt}\Lambda\psi_j$.
By \eqref{b-bound}, $\|b(t-s)J(s)\|_{\mathcal H}\le C(t-s)^{-1/2}\|J(s)\|_{L^2(\Omega_m)}$ for $0<s<t$.
The convolution is therefore well defined in $\mathcal H$, and completeness of $(\psi_j)$ gives
\[
 U_J(t)=P(t)U_0-\ell_m\int_0^t b(t-s)J(s)\dd s
 \quad\text{in }\mathcal H.
\]
Taking radial profiles yields \eqref{particleformula}.

To prove time continuity, set $X_m=L^2(\Omega_m;C([0,R_m]))$.
Strong continuity of $\PP_m$ and dominated convergence give $\PP_m(\cdot)c_{20}\in C([0,\tau];X_m)$.
Write $W(t)=c_{2,J}(t)-\PP_m(t)c_{20}$ and extend $t\mapsto b_m(\cdot,t)$ and $J$ by zero outside $(0,\tau)$.
For $t,t+\sigma\in[0,\tau]$, \eqref{particleformula} gives
\[
 \|W(t+\sigma)-W(t)\|_{X_m}
 \le \ell_m\|J\|_{L^\infty(0,\tau;L^2(\Omega_m))}
 \|b_m(\cdot,\cdot+\sigma)-b_m\|_{L^1(\mathbb R;C([0,R_m]))}.
\]
By \eqref{b-bound}, the extended kernel belongs to this $L^1$ space, so the right-hand side tends to zero as $\sigma\to0$.
The continuous representative of $c_{2,J}$ agrees with its Sobolev representative on $[R_m/2,R_m]$ for a.e. $(x,t)$.
Thus evaluation at $R_m$ gives $\bar c_{2,J}\in\mathcal S_\tau$ with $\bar c_{2,J}(0)=\bar c_{20}$.

Finally, we prove \eqref{particle:range} and \eqref{particle:stability}.
By \eqref{b-bound}, $\ell_m\|b_m(\cdot,t)\|_{C([0,R_m])}\le C_b t^{-1/2}$ for $0<t\le1$ with a common $C_b$ for both electrodes.
Hence \eqref{particleformula} gives
\[
 \|W(t)\|_{L^\infty(\Omega_m;C([0,R_m]))}
 \le C_b\|J\|_{L^\infty((0,\tau)\times\Omega_m)}
 \int_0^t(t-s)^{-1/2}\dd s,
\]
which proves \eqref{particle:range} since the integral equals $2\sqrt t$.
On each $\Omega_m$,
\[
 (\bar c_{2,J}-\bar c_{2,J'})(t)
 =-\ell_m\int_0^t b_m(R_m,t-s)(J-J')(s)\dd s .
\]
Combining the two electrodes and applying Minkowski's inequality gives
\begin{align*}
 \|(\bar c_{2,J}-\bar c_{2,J'})(t)\|_{L^2(\Omega_2)}
 &\le C_b\int_0^t\frac{\|(J-J')(s)\|_{L^2(\Omega_2)}}{\sqrt{t-s}}\dd s\\
 &\le 2C_b\sqrt t\,\|J-J'\|_{L^\infty(0,\tau;L^2(\Omega_2))}.
\end{align*}
Taking the supremum in $t$ proves \eqref{particle:stability}.
\end{proof}

\subsection{Proof of the main theorem}
For $0<\tau\le\tau_0$, Propositions~\ref{macro} and~\ref{response} define the map
\[
 \mathcal T:E_\tau\longrightarrow\mathcal S_\tau,\qquad
 \mathcal T s=\bar c_{2,J_s}.
\]
The prescribed surface concentration is consistent with the particle diffusion problem precisely when $s=\mathcal T s$.

\begin{proof}[Proof of Theorem~\ref{dim:main}]
Let $s\in E_\tau$.
By Proposition~\ref{response}, $(\mathcal T s)(0)=\bar c_{20}$.
Since $\PP_m(t)$ preserves order and constants, \ref{ass:initial}, \eqref{macroest} and \eqref{particle:range} give
\begin{align*}
 c_m^-+\delta&\le\PP_m(t)c_{20}\le c_m^+-\delta,\\
 \|c_{2,J_s}(t)-\PP_m(t)c_{20}\|_{L^\infty(\Omega_m;C([0,R_m]))}
 &\le 2C_b M\sqrt t .
\end{align*}
Thus $c_{2,J_s}$ takes values in $K_m$ and $\mathcal T(E_\tau)\subset E_\tau$ whenever $2C_bM\sqrt\tau\le\delta$.
For $s,s'\in E_\tau$, \eqref{particle:stability} and \eqref{macroest} yield
\begin{align*}
 \|\mathcal T s-\mathcal T s'\|_{\mathcal S_\tau}
 &\le 2C_b\sqrt\tau\,\|J_s-J_{s'}\|_{L^\infty(0,\tau;L^2(\Omega_2))}\\
 &\le 2C_b L\sqrt\tau\,\|s-s'\|_{\mathcal S_\tau}.
\end{align*}
Choose $0<\tau\le\tau_0$ so that $2C_bM\sqrt\tau\le\delta$ and $2C_bL\sqrt\tau<1$.
Then $\mathcal T$ is a contraction on $E_\tau$.

Banach's fixed-point theorem yields a unique $s\in E_\tau$ satisfying
\[
 s=\mathcal T s=\bar c_{2,J_s}.
\]
Consequently, the macroscopic weak solution from Proposition~\ref{macro} together with $c_2=c_{2,J_s}$ from Proposition~\ref{response} satisfies Definition~\ref{dim:def}.
These propositions give the asserted continuity of $c_1$ and $c_2$, and Corollary~\ref{pot:weak-bounds} gives the bounds on the potentials and reaction current.

Conversely, let $(\phi_1,\phi_2,c_1,c_2)$ be any admissible normalized weak solution.
By Corollary~\ref{pot:weak-bounds}, $J\in L^\infty((0,\tau)\times\Omega_2)$.
Proposition~\ref{response} gives $c_2=c_{2,J}$ and $s=\bar c_2\in\mathcal S_\tau$ with $s(0)=\bar c_{20}$.
By Definition~\ref{dim:def}(ii) and the trace property following \eqref{dim:trace}, $s(t)$ satisfies the electrodewise bounds for a.e. $t$, hence for every $t$ by continuity and closedness in $L^2(\Omega_2)$.
Thus $s\in E_\tau$, and Proposition~\ref{macro} yields
\[
 J=J_s,\qquad s=\bar c_{2,J}=\bar c_{2,J_s}=\mathcal T s.
\]
Uniqueness of the fixed point determines $s$, and Propositions~\ref{macro} and~\ref{response} then determine all four unknowns uniquely.
\end{proof}

\begin{remark}[Time continuity of the potentials and reaction current]
\label{dim:switch}
If $I\in C([0,T];L^q(\partial\Omega_2))$, then \eqref{potlip} and the time continuity of $c_1$ and $\bar c_2$ give
\[
 \phi_1-\Psi(c_1)\in C([0,\tau];V),\qquad
 \phi_2\in C([0,\tau];V_s),\qquad
 J|_{\Omega_2}\in C([0,\tau];L^2(\Omega_2)).
\]
Since $\Psi(c_1)\in C([0,\tau];C(\overline\Omega))$, we also have $\phi_1\in C([0,\tau];L^2(\Omega))$.
For piecewise continuous $I$, these conclusions hold on each interval of continuity.
\end{remark}

\begin{remark}[Terminal voltage]\label{dim:voltage}
Let $\Gamma_m=\Gamma\cap\partial\Omega_m$ have positive surface measure for $m\in\{\mathrm n,\mathrm p\}$.
We define the terminal voltage as the difference of the mean solid potentials on the two current collectors,
\[
 V_{\rm cell}(t)=
 \frac{1}{|\Gamma_{\rm p}|}\int_{\Gamma_{\rm p}}\operatorname{Tr}\phi_2(t)\dd S
 -\frac{1}{|\Gamma_{\rm n}|}\int_{\Gamma_{\rm n}}\operatorname{Tr}\phi_2(t)\dd S .
\]
This difference is independent of the potential normalization.
By the trace theorem, each average is a bounded linear functional on $V_s$.
Thus Remark~\ref{dim:switch} gives $V_{\rm cell}\in C([0,\tau])$ if $I\in C([0,T];L^q(\partial\Omega_2))$.
For piecewise continuous $I$, $V_{\rm cell}$ is piecewise continuous.
\end{remark}

\begin{remark}[An equivalent scale-decoupled formulation]
\label{dim:decoupling}
Setting $r=R_m$ in \eqref{particleformula} gives
\begin{equation}\label{eq:surface-memory}
 \bar c_2(x,t)=(\PP_m(t)c_{20}(x,\cdot))(R_m)
 -\ell_m\int_0^t b_m(R_m,t-h)J(x,h)\dd h .
\end{equation}
Equations \eqref{dim:weak-e}--\eqref{dim:weak-c} and \eqref{eq:surface-memory} form a closed system for $(\phi_1,\phi_2,c_1,\bar c_2)$ with $J$ given by \eqref{dim:eta} and \eqref{dim:reaction}.
Conversely, given a macroscopic weak solution with $\bar c_2\in E_\tau$ satisfying \eqref{eq:surface-memory}, \eqref{particleformula} recovers the unique solution of \eqref{dim:weak-p} with initial value $c_{20}$ and trace $\bar c_2$.
On the interval chosen above, \eqref{macroest} and \eqref{particle:range} ensure $c_{2,J}\in K_m$ almost everywhere.
Eliminating the interior particle concentrations reduces the size of the coupled system (see, e.g., \citet{newman_band_1968,xie_surface_2021,xu_twice_2026}).
\end{remark}

\bibliographystyle{apalike}
\bibliography{references}

\begin{thebibliography}{}

\bibitem[Bermejo, 2021]{bermejo_numerical_2021}
Bermejo, R. (2021).
\newblock Numerical analysis of a finite element formulation of the {P2D} model for {Lithium}-ion cells.
\newblock {\em Numerische Mathematik}, 149(3):463--505.

\bibitem[Brezis, 2011]{brezis_functional_2011}
Brezis, H. (2011).
\newblock {\em Functional Analysis, Sobolev Spaces and Partial Differential Equations}.
\newblock Universitext. Springer, New York.

\bibitem[Browder, 1965]{browder1965nonlinear}
Browder, F.~E. (1965).
\newblock Nonlinear monotone operators and convex sets in {Banach} spaces.
\newblock {\em Bulletin of the American Mathematical Society}, 71(5):780--786.

\bibitem[Cross et~al., 2025]{cross_viability_2025}
Cross, N.~R., Li, H., Roy, T., Ehlinger, V.~M., Lin, T.~Y., Brady, N.~W., Chandrasekaran, S., Worsley, M.~A., and Bucci, G. (2025).
\newblock Viability of additively manufactured electrodes for lithium-ion batteries.
\newblock {\em ACS Applied Engineering Materials}, 3(1):214--224.

\bibitem[Doyle et~al., 1993]{doyle_DFN_modeling_1993}
Doyle, M., Fuller, T.~F., and Newman, J. (1993).
\newblock Modeling of galvanostatic charge and discharge of the lithium/polymer/insertion cell.
\newblock {\em Journal of The Electrochemical Society}, 140(6):1526--1533.

\bibitem[Doyle et~al., 2018]{doyle_erratum_2018}
Doyle, M., Fuller, T.~F., and Newman, J. (2018).
\newblock Erratum: Modeling of galvanostatic charge and discharge of the lithium/polymer/insertion cell [{J. Electrochem. Soc.}, 140, 1526 (1993)].
\newblock {\em Journal of The Electrochemical Society}, 165(11):X13.

\bibitem[Drummond et~al., 2025]{drummond_graded_2025}
Drummond, R., Tredenick, E.~C., Kirk, T.~L., Forghani, M., Grant, P.~S., and Duncan, S.~R. (2025).
\newblock Graded lithium-ion battery pouch cells to homogenise current distributions and reduce lithium plating.
\newblock {\em Journal of The Electrochemical Society}, 172(1):010518.

\bibitem[Díaz et~al., 2019]{diaz_well-posedness_2019}
Díaz, J.~I., Gómez-Castro, D., and Ramos, A.~M. (2019).
\newblock On the well-posedness of a multiscale mathematical model for {Lithium}-ion batteries.
\newblock {\em Advances in Nonlinear Analysis}, 8(1):1132--1157.

\bibitem[Fuller et~al., 1994]{fuller_simulation_1994}
Fuller, T.~F., Doyle, M., and Newman, J. (1994).
\newblock Simulation and optimization of the dual lithium ion insertion cell.
\newblock {\em Journal of The Electrochemical Society}, 141(1):1--10.

\bibitem[Guedes~de Figueiredo et~al., 2011]{guedes_de_figueiredo_sobolev_2011}
Guedes~de Figueiredo, D., Moreira~dos Santos, E., and Hiroshi~Miyagaki, O. (2011).
\newblock Sobolev spaces of symmetric functions and applications.
\newblock {\em Journal of Functional Analysis}, 261(12):3735--3770.

\bibitem[Joly et~al., 2025]{joly_geometric_2025}
Joly, R., Allaire, G., and De~Loubens, R. (2025).
\newblock Geometric optimization of a lithium-ion battery with the {Doyle--Fuller--Newman} model.
\newblock {\em Journal of Computational Physics}, 543:114390.

\bibitem[Kr{\"o}ner, 2016]{kroener_mathematical_2016}
Kr{\"o}ner, C. (2016).
\newblock {\em A mathematical exploration of a {PDE} system for lithium-ion batteries}.
\newblock PhD thesis, UC Berkeley.

\bibitem[Lions and Magenes, 1972]{lions_magenes_nonhomogeneous_1972}
Lions, J.-L. and Magenes, E. (1972).
\newblock {\em Non-Homogeneous Boundary Value Problems and Applications, {Vol. I}}, volume 181 of {\em Grundlehren der mathematischen Wissenschaften}.
\newblock Springer-Verlag, Berlin, Heidelberg.

\bibitem[Minty, 1963]{minty1963monotonicity}
Minty, G.~J. (1963).
\newblock On a \textquotedblleft monotonicity\textquotedblright{} method for the solution of nonlinear equations in {Banach} spaces.
\newblock {\em Proceedings of the National Academy of Sciences}, 50(6):1038--1041.

\bibitem[Newman, 1968]{newman_band_1968}
Newman, J. (1968).
\newblock Numerical solution of coupled, ordinary differential equations.
\newblock {\em Industrial \& Engineering Chemistry Fundamentals}, 7(3):514--517.

\bibitem[Nittka, 2011]{nittka_regularity_2011}
Nittka, R. (2011).
\newblock Regularity of solutions of linear second order elliptic and parabolic boundary value problems on {Lipschitz} domains.
\newblock {\em Journal of Differential Equations}, 251(4):860--880.

\bibitem[Roy et~al., 2026]{roy_scalable_2026}
Roy, T., Brady, N.~W., Bucci, G., Cross, N.~R., Ehlinger, V.~M., Lin, T.~Y., Li, H., and Worsley, M.~A. (2026).
\newblock Scalable preconditioners for the pseudo-{4D} {DFN} lithium-ion battery model.
\newblock {\em arXiv preprint arXiv:2602.07225}.

\bibitem[Schm{\"u}dgen, 2012]{schmudgen_unbounded_2012}
Schm{\"u}dgen, K. (2012).
\newblock {\em Unbounded Self-adjoint Operators on Hilbert Space}, volume 265 of {\em Graduate Texts in Mathematics}.
\newblock Springer, Dordrecht.

\bibitem[Stein, 1970]{stein_singular_1970}
Stein, E.~M. (1970).
\newblock {\em Singular Integrals and Differentiability Properties of Functions}, volume~30 of {\em Princeton Mathematical Series}.
\newblock Princeton University Press, Princeton, NJ.

\bibitem[Timms et~al., 2021]{timms_pouch_2021}
Timms, R., Marquis, S.~G., Sulzer, V., Please, C.~P., and Chapman, S.~J. (2021).
\newblock Asymptotic reduction of a lithium-ion pouch cell model.
\newblock {\em SIAM Journal on Applied Mathematics}, 81(3):765--788.

\bibitem[Wu et~al., 2006]{wu_well-posedness_2006}
Wu, J., Xu, J., and Zou, H. (2006).
\newblock On the well-posedness of a mathematical model for {Lithium}-ion battery systems.
\newblock {\em Methods and Applications of Analysis}, 13(3):275--298.

\bibitem[Xie and Cheng, 2021]{xie_surface_2021}
Xie, Y. and Cheng, X. (2021).
\newblock A new solution to the spherical particle surface concentration of lithium-ion battery electrodes.
\newblock {\em Electrochimica Acta}, 399:139391.

\bibitem[Xu and Cao, 2026a]{xu2024DFNsemiFEM}
Xu, S. and Cao, L. (2026a).
\newblock Optimal convergence in finite element semidiscrete error analysis of the {Doyle--Fuller--Newman} model beyond one dimension with a novel projection operator.
\newblock {\em IMA Journal of Numerical Analysis}, 46(5):2164--2190.

\bibitem[Xu and Cao, 2026b]{xu_twice_2026}
Xu, S. and Cao, L. (2026b).
\newblock Optimal-rate error estimates and a twice decoupled solver for a backward {Euler} finite element scheme of the {Doyle--Fuller--Newman} model of lithium-ion cells.
\newblock {\em Journal of Computational and Applied Mathematics}, 476:117131.

\bibitem[Xu, 2023]{xu_life_2023}
Xu, X. (2023).
\newblock Life span of solutions to a {PDE} model for lithium-ion batteries in high space dimensions.
\newblock {\em Methods and Applications of Analysis}, 30(1):27--52.

\bibitem[Zhang et~al., 2013]{zhang_current_2013}
Zhang, G., Shaffer, C.~E., Wang, C.-Y., and Rahn, C.~D. (2013).
\newblock In-situ measurement of current distribution in a {Li-ion} cell.
\newblock {\em Journal of The Electrochemical Society}, 160(4):A610--A615.

\end{thebibliography}
\end{document}